\documentclass[reqno,12pt]{amsart}

\usepackage{amsthm, amsmath, amssymb, stmaryrd}
\usepackage[utf8]{inputenc}
\usepackage[T1]{fontenc}

\usepackage{xcolor}
\usepackage[hyphenbreaks]{breakurl}
\usepackage[hyphens]{url}
\usepackage{systeme}
\usepackage[shortlabels]{enumitem}
\usepackage[hidelinks]{hyperref}
\usepackage{microtype}

\usepackage{bm}
\usepackage[margin=1in]{geometry}

\usepackage[textsize=scriptsize,backgroundcolor=orange!5]{todonotes}

\usepackage[noabbrev,capitalize,sort]{cleveref}
\crefname{equation}{}{}
\crefname{enumi}{}{}
\numberwithin{equation}{section}

\usepackage{mathtools}
\newtheorem{theorem}{Theorem}[section]
\newtheorem{proposition}[theorem]{Proposition}
\newtheorem{lemma}[theorem]{Lemma}

\theoremstyle{definition}
\newtheorem{definition}[theorem]{Definition}

\theoremstyle{remark}

\newcommand{\abs}[1]{\left\lvert#1\right\rvert}

\newcommand{\floor}[1]{\left\lfloor #1 \right\rfloor}

\DeclareMathOperator{\mult}{mult}

\DeclareMathOperator{\IM}{IM}

\newcommand{\tr}{\mathrm{tr}}

\newcommand{\FF}{\mathbb{F}}
\newcommand{\QQ}{\mathbb{Q}}
\newcommand{\RR}{\mathbb{R}}

\newcommand{\ZZ}{\mathbb{Z}}

\newcommand{\cL}{\mathcal L}

\newcommand{\cP}{\mathcal P}

\newcommand{\cO}{\mathcal O}

\newcommand{\cA}{\mathcal A}

\newcommand{\fm}{\mathfrak{m}}

\newcommand{\F}{\mathbb F}

\newlength{\hght}

\makeatletter
\newcommand\thankssymb[1]{\textsuperscript{\@fnsymbol{#1}}}
\makeatother

\author[Chao]{Ting-Wei Chao\thankssymb{1}}
\author[Hunter]{Zach Hunter \thankssymb{2}}
\author[Pohoata]{Cosmin Pohoata \thankssymb{3}}
\author[Yu]{Hung-Hsun Hans Yu\thankssymb{4}}
\author[Zhang]{Shengtong Zhang\thankssymb{5}}

\thanks{\thankssymb{1}Department of Mathematics, Massachusetts Institute of Technology, USA. Email: {\tt twchao@mit.edu}}
\thanks{\thankssymb{4}Department of Mathematics, Princeton University, USA. \@.  Email: {\tt hansonyu@princeton.edu}}
\thanks{\thankssymb{3}Department of Mathematics, Emory University, Atlanta, USA. Email: {\tt cosmin.pohoata@emory.edu}}
\thanks{\thankssymb{2}Department of Mathematics, ETH Zurich, Switzerland. Email: {\tt{zach.hunter@math.ethz.ch}}}
\thanks{\thankssymb{5}Department of Mathematics, Stanford University, USA\@.  Email: {\tt stzh1555@stanford.edu}. Funded by a Simons Dissertation Fellowship in Mathematics.}

\title{The Nikodym Set problem over finite fields}

\begin{document}

\maketitle

\begin{abstract}
A Nikodym set over finite fields is a set of points $N \subseteq \FF_q^d$ such that for each point $p$ in $\FF_q^d$, there is a line $\ell$ passing $p$ such that $\ell \backslash \{p\} \subseteq N$. We show that for all prime $q$, the smallest Nikodym set in $\FF_q^d$ has size $q^d - q^{d - 2^{1 - d} - o(1)}$.
\end{abstract}

\section{Introduction}

Let $\FF_q$ be a finite field with $q$ elements, and fix an integer $d\geq 2$.
A set $N\subseteq\FF_q^d$ is called a \emph{Nikodym set} if every point
$p\in\FF_q^d$ lies on an affine line $\ell_p$ satisfying
\[
    \ell_p\setminus\{p\}\subseteq N.
\]
If this condition is imposed only on points $p\notin N$, we call $N$ a
\emph{weak Nikodym set}. The finite field Nikodym problem asks how small a Nikodym set can be. This problem was raised by a number of authors \cite{FLS10, GKS12, Guth2013} around the 2010s as a natural analogue of the Euclidean Nikodym set problem, whose study dates back to Nikodym in 1927 \cite{Falconer1986, Nikodym1927}. We are primarily interested in the setting where the dimension is fixed and the field size tends to infinity.

The finite field Nikodym set problem is closely connected to the finite field Kakeya problem,
introduced by Wolff~\cite{Wol99} as a discrete model of the Euclidean Kakeya
problem. A \emph{Kakeya set} in $\FF_q^d$ contains an affine line in every
direction. Dvir~\cite{Dvir09} proved that every such set has at least $c_dq^d$
points, using a polynomial argument that has had a substantial influence
on discrete geometry. The leading constant was subsequently determined
by Bukh and Chao~\cite{BC21}, who showed that
\[
    |K|\geq \frac{q^d}{(2-1/q)^{d-1}}.
\]
Together with the constructions in~\cite{SS08}, this gives a minimum
size of $2^{1-d}q^d+O_d(q^{d-1})$ for Kakeya sets.

For Nikodym sets, a projective transformation argument transfers the Kakeya
lower bound up to a lower-order error; see~\cite[Appendix A]{Tao26}. Thus every Nikodym set satisfies
\[
    |N|\geq \bigl(2^{1-d}-o_{q\to\infty}(1)\bigr)q^d.
\]
However, no matching construction was proposed. The central conjecture is whether the density must tend to one. Prior to our work, a substantial advance was made by Guo, Kopparty, and Sudan~\cite{GKS12}. For each fixed prime $p$ and dimension $d$, they proved that there is an $\varepsilon=\varepsilon(d,p)>0$ such that every Nikodym set over a field
$\FF_q$ of characteristic $p$ has size at least
\[
    q^d-q^{(1-\varepsilon)d}.
\]
Their result establishes the density-one conclusion in bounded
characteristic. Obtaining such a conclusion uniformly over all finite
fields, including prime fields, has remained a central difficulty. Feng, Li and Shen \cite{FLS10} and Vinh \cite{Vinh2011} proved the stronger estimate $|N|\geq q^2-O(q^{3/2})$ in dimension two via linear algebra and double counting. However, the central incidence estimate used in both arguments seems difficult to generalize to dimension $3$ and above.

Recently, there are efforts towards constructing small finite-field Nikodym sets. We focus on the case where $q$ is prime. Tao \cite{Tao26} shows that one can construct finite-field Nikodym sets of size $q^d - (d - 1 + o(1)) q^{d - 1} \log q$ using probabilistic methods, and improved the constant to $\frac{d - 2}{\log 2}$ by removing random quadratic surfaces. Hunter, Pohoata, Verstraete and Zhang \cite{HPVZ} gave a polynomial improvement, constructing finite--field Nikodym sets of size $q^d - q^{d - \epsilon_d + o(1)}$ with $\epsilon_d \lesssim (\log d)^{-1}$. Furthermore, they showed that this construction has applications to the minimal distance problem \cite{CPZ25} and minimal blocking set problem \cite{Szonyi1992}. In a recent paper \cite{Pohoata}, Pohoata subsequently solved the minimal distance problem and closed the gap for planar Nikodym sets by constructing weak Nikodym sets in $\FF_q^2$ with size $q^2 - q^{3 / 2 - o(1)}$ along a sequence of primes $q$.

In this paper, we show that finite field Nikodym sets have density tending to one, with an explicit power saving for the size of its complement. Furthermore, we generalize the ideas from \cite{Pohoata} to significantly improve the constructions in \cite{HPVZ}, closing the gap between the lower and upper bounds over prime fields.

\begin{theorem}\label{thm:nikodym}
For every integer $d\geq 2$, there is a constant $C_d>0$ such that, for
every prime power $q$ and every weak Nikodym set $N\subseteq\FF_q^d$, we have
\[
    |N|\geq q^d-C_dq^{d-2^{1-d}}.
\]
Furthermore, for every $\epsilon > 0$, there is a constant $Q > 0$ such that for every prime $q \geq Q$, there exists a Nikodym set $N\subseteq\FF_q^d$ such that
\[
    |N| \leq q^d- q^{d-2^{1-d}-\epsilon}.
\]
\end{theorem}
Thus we have the exact power saving for the size of the complement of a finite field Nikodym set. Among other things, this refutes a conjectured power saving in \cite{CY26}.

Following \cite{HPVZ}, it is useful to express the problem in terms of point-line incidences.
Let $N$ be a weak Nikodym set. Writing $\cP=\FF_q^d\setminus N$, the weak Nikodym condition says that each
$p\in \cP$ admits a line $\ell_p$ with $\ell_p\cap P=\{p\}$. Thus, these points $\cP$ and the lines $\cL = \{\ell_p: p \in \cP\}$ form an induced matching in the bipartite incidence graph of points and affine lines; in this paper we simply call such a point line pair $(\cP, \cL)$ an \emph{induced matching}. If $\IM(d,q)$ denotes the maximum size of such a matching, then the lower bound in Theorem~\ref{thm:nikodym} is equivalent to the following theorem.
\begin{theorem}
    \label{thm:nikodym-upper}
    For each $d$, there is a constant $C_d > 0$ such that for every prime $q$ we have
    $$\IM(d,q) \leq C_d q^{d-2^{1-d}}.$$    
\end{theorem}
On the other hand, we define a \emph{product induced matching} as an induced matching whose underlying point set $\cP$ is of cartesian product form $\cP = \cP_1 \times \cdots \times \cP_d$ with $\cP_i \subseteq\FF_q$. If $(\cP, \cL)$ is a product induced matching in $\FF_q^d$, the complement $\FF_q^d \backslash \cP$ is a finite field Nikodym set: for $p \in \cP$ we choose the line $\ell_p \in \cL$, and for $p \notin \cP$ we must have $p_i \notin \cP_i$ for some coordinate $i$, in which case we choose any line passing through $p$ that fixes coordinate $i$. Therefore, let $\IM^{\times}(d,q)$ denote the maximum size of such a product induced matching. The upper bound in Theorem~\ref{thm:nikodym} follows from the next theorem.
\begin{theorem}
    \label{thm:nikodym-lower}
     For every $d > 0$ and every $\epsilon > 0$, there is a constant $Q > 0$ such that for every prime $q \geq Q$, we have
    $$\IM^{\times}(d,q) \geq q^{d-2^{1-d}-\epsilon}.$$    
\end{theorem}
The rest of the paper is organized as follows. Section~\ref{sec:upper-1} is devoted to the proof of Theorem~\ref{thm:nikodym-upper}. Section~\ref{sec:lower} is devoted to the construction in Theorem~\ref{thm:nikodym-lower}. We will explain the proof strategy in Section~\ref{sec:upper-1} and Section~\ref{sec:lower} respectively.

\bigskip

\textbf{AI disclosure. }GPT 5.6 Pro, prompted by the authors, supplied most mathematical ideas in this paper. GPT 6 Astra was used to assist in writing the paper. The authors checked all mathematical arguments and rewrote them by hand. They take responsibility for the mathematical content. A Lean formalization of Theorem~\ref{thm:nikodym} produced by Opus 5.5 has been registered on Palomar \cite{palomar}.

\section{Upper bound}
\label{sec:upper-1}
We write $A\lesssim_x B$ if there is some positive constant $C_x$ only depending on $x$ with $A\leq C_xB$.
We will prove \cref{thm:nikodym-upper}, namely
\[\IM(d,q)\lesssim_d q^{d-2^{1-d}}.\]
\subsection{Proof Strategy}
The proof strategy is to iteratively find polynomials of small degrees that vanish on the lines while cutting the ambient space. 
Starting from the entire $d$-dimensional space, after $(d-1)$ stages of cutting, we will be left with some curves containing all the lines.
The (total) degree of the curves thus bounds the number of lines, and the degree can be controlled using B\'ezout's theorem assuming we have good bounds on the degrees of the polynomials.

To simplify the presentation, we instead prove a strengthened statement by induction.
To avoid confusion, we will work over the algebraic closure $\bar{\FF}$ of $\FF_q$.
For any variety $V\subseteq \bar{\FF}^d$, a set of points $\cP$ and a set of lines $\cL$ is an \emph{induced matching contained in $V$} if it satisfies the following:
\begin{enumerate}
    \item $p\in V\cap \FF_q^d$ for all $p\in \cP$;
    \item $\ell\subseteq V$ and $\abs{\ell\cap \FF_q^d}=q$;
    \item $\cL$ can be labeled as $(\ell_p)_{p\in \cP}$ so that for any $p,p'\in \cP$, we have $p'\in \ell_p$ if and only if $p=p'$.
\end{enumerate}
Define $\IM(V)$ to be the maximum size of an induced matching contained in $V$.
\begin{theorem}\label{thm:nikodym-in-variety}
    For any irreducible $r$-dimensional variety $V$ in $\bar{\FF}^d$, we have
    \[\IM(V)\lesssim_d q^{r-2^{1-r}}\deg V.\]
\end{theorem}

As mentioned above, given an induced matching contained in $V$, we would like to find a polynomial of small degree vanishing on all the lines but not identically on $V$.
Although this is done by a relatively straightforward parameter counting argument, the computation is slightly messy.
We thus defer the computation and show first how the following claim implies \cref{thm:nikodym-in-variety}.
\begin{lemma}\label{lem:key-parameter-counting}
    Let $V$ be an irreducible $r$-dimensional variety in $\bar{\FF}^d$ with $r\geq 2$.
    For any induced matching $(\cP,\cL)$ contained in $V$, there exists a polynomial $f$ satisfying the following two conditions:
    \begin{enumerate}
        \item $f$ vanishes on all the lines in $\cL$ but not identically on $V$;
        \item $\deg f\lesssim_d \frac{q^{r+1}\deg V}{\abs{\cP}}$.
    \end{enumerate} 
\end{lemma}
\begin{proof}[Proof of \cref{thm:nikodym-in-variety} assuming \cref{lem:key-parameter-counting}]
    The statement for $r=0,1$ clearly holds.
    Now suppose that $r\geq 2$, and the statement holds for $r-1$.
    Let $(\cP,\cL)$ be any induced matching contained in $V$.
    Let $f$ be a polynomial satisfying the two conditions listed in \cref{lem:key-parameter-counting}.
    Let $W_1,\ldots, W_s$ be the irreducible components of $Z(f)\cap V$, which are all $(r-1)$-dimensional by Krull's principal ideal theorem.
    For each $i\in [s]$, let $\cL_i$ be the set of lines in $\cL$ contained in $W_i$, and let $\cP_i$ be the set of points $p$ with $\ell_p\in \cL_i$.
    Since $f$ vanishes on all the lines, we have
    \[\cL = \bigcup_{i\in[s]}\cL_i.\]
    Moreover, it is clear that $(\cP_i, \cL_i)$ is an induced matching contained in $W_i$.
    Therefore
    \[\abs{\cP} = \abs{\cL}\leq \sum_{i=1}^{s}\abs{\cL_i}\leq \sum_{i=1}^{s}\IM(W_i)\lesssim_d q^{r-1-2^{2-r}}\sum_{i=1}^{s}\deg W_i\]
    by the inductive hypothesis.
    By B\'ezout's theorem, $\sum_{i=1}^{s}\deg W_i\leq \deg f\deg V$.
    Plugging in the bound on $\deg f$, we obtain
    \[\abs{\cP}\lesssim_d q^{r-1-2^{2-r}}\cdot \frac{q^{r+1}\deg V}{\abs{\cP}}\cdot \deg V = \frac{\left(q^{r-2^{1-r}}\deg V\right)^2}{\abs{\cP}}.\]
    Rearranging gives the desired inequality.
\end{proof}
We will prove \cref{lem:key-parameter-counting} in the rest of the section.
To motivate the proof, we first consider the case when $V = \bar{\FF}^d$.

\subsection{The special case $V=\bar{\FF}^d$.}
To find a polynomial of low degree vanishing on all the lines, we will use a parameter counting argument similar to the ones in \cite{Dvir09} and \cite{DKSS13}.
We first make an observation that for any positive integer $n$, the following two conditions force $f$ to vanish on all the lines in $\cL$:
\begin{enumerate}
    \item $\deg f \leq (q-1)n-1$;
    \item $\mult_p(f)\geq n$ for all $p\in \FF_q^d\backslash \cP$.
\end{enumerate}
Indeed, each line in $\cL$ passes through precisely $(q-1)$ points in $\FF_q^d\backslash \cP$, and so B\'ezout's theorem forces $f$ to vanish identically on the line.

To find a polynomial satisfying the two conditions, we consider the following vector spaces.
For any positive integer $D$, let $P(D)$ be the space of polynomials on $\bar{\FF}^d$ with degree at most $D$.
We know that
\[\dim_{\bar{\FF}}P(D) = \binom{D+d}{d}.\]
Furthermore, for any positive integers $D_1,D_2$ and a point $p\in \FF_q^d$, we may define the \emph{expansion map} $\phi_p:P(D_1)\to P(D_2)$ at $p$ by simply expanding the polynomial at $p$ and discarding any terms of degree more than $D_2$.
Then the space of polynomials satisfying the two conditions is precisely the kernel of the map
\[\bigoplus_{p\in \FF_q^d\backslash \cP}\phi_p:P((q-1)n-1)\to P(n-1)^{\FF_q^d\backslash \cP}.\]
To make sure that there is a nonzero polynomial in the kernel, it suffices to choose $n$ so that the dimension of the left hand side is strictly larger than the dimension of the right hand side.
In other words, we would like to choose $n$ so that
\[\binom{(q-1)n+d-1}{d}> (q^d-\abs{\cP})\binom{n+d-1}{d}.\]
Some calculation shows that as long as $\abs{\cP}$ is much larger than $q^{d-1}$, taking $n = C_dq^d/\abs{\cP}$ for some sufficiently large constant $C_d$ depending on $d$ suffices.
As we will carry out the computation for general $V$ later, we omit it here.

\subsection{Modification and reduction to an inequality}To generalize this argument to an arbitrary irreducible variety $V$ within $\bar{\FF}^d$, we need to modify both the source and the target of the linear map.
Doing so requires several basic algebro-geometric notions, and we will introduce them when needed.

In the previous setting where $V=\bar{\FF}^d$, we just needed to ensure that $f$ is nonzero as any nonzero polynomial does not vanish identically on $\bar{\FF}^d$.
This is no longer always true when $V$ can be any irreducible variety in $\bar{\FF}^d$: in fact, the defining ideal $I$ of $V$ contains precisely the polynomials that vanish identically on $V$.
For any positive integer $D$, let $I(D)$ be the polynomials in $I$ with degree at most $D$.
Then instead of $P(D)$, we should now do parameter counting on the space $P(D)/I(D)$, where the quotient is taken as vector spaces over $\bar{\FF}$.
The dimension of this space is precisely the value of what is called the \emph{Hilbert function} of $V$.

\begin{definition}
    Let $V$ be any variety in $\bar{\FF}^d$ with defining ideal $I$.
    The Hilbert function $h_V$ of $V$ is a function $\ZZ\to \ZZ$ defined by 
    \[h_V(D) = \dim_{\bar{\FF}}P(D)/I(D).\]
    Here $h_V(D)=0$ if $D<0$.
\end{definition}

Having modified the source, we also need to modify the target. 
This is because the expansion map $\phi_p:P(D_1)\to P(D_2)$ may not be well-defined after quotienting out polynomials in $I(D_1)$.
To make it well-defined, let $\fm_p$ be the ideal of polynomials vanishing at $p$.
Then we can replace $P(D_2)$ with $\bar{\FF}[x_1,\ldots,x_d]/\langle\fm_p^{D_2+1},I\rangle$: modding out $\fm_p^{D_2+1}$ discards all higher-order terms at $p$, whereas modding out $I$ makes the expansion map well-defined even after quotienting out $I(D_1)$.
The dimension of this new vector space is the value of what is known as the \emph{Hilbert--Samuel function} of $V$ at $p$.

\begin{definition}
    Let $V$ be any variety in $\bar{\FF}^d$ with defining ideal $I$.
    Let $p$ be any point in $\bar{\FF}^d$ and let $\fm_p$ be the ideal of polynomials vanishing at $p$.
    The Hilbert--Samuel function $h_{p,V}$ of $V$ at $p$ is a function $\ZZ\to \ZZ$ defined by 
    \[h_{p,V}(n) = \dim_{\bar{\FF}} \bar{\FF}[x_1,\ldots, x_d]/\langle \fm_p^n,I\rangle.\]
    Here $h_{p,V}(n)=0$ if $n\leq 0$.
    Also it is easy to observe that if $p\not\in V$ then $h_{p,V}(n)=0$.
\end{definition}

We are now ready to reduce \cref{lem:key-parameter-counting} to an inequality between the Hilbert function and Hilbert--Samuel functions.

\begin{lemma}\label{lem:key-inequality}
    Let $V$ be an irreducible variety in $\bar{\FF}^d$ and $(\cP,\cL)$ be an induced matching contained in $V$.
    Suppose that $n$ is a positive integer such that
    \[h_V((q-1)n-1) > \sum_{p\in (\FF_q^d\backslash\cP)\cap V}h_{p,V}(n),\]
    then there exists a polynomial $f$ with $\deg f < (q-1)n$ that vanishes on all lines in $\cL$ while not being identically zero on $V$.
\end{lemma}
\begin{proof}
    Consider the natural projection map
    \[P((q-1)n-1)/I((q-1)n-1)\to \bigoplus_{p\in (\FF_q^d\backslash\cP)\cap V}\bar{\FF}[x_1,\ldots, x_d]/\langle \fm_p^n,I\rangle.\]
    By the assumption, the left hand side has larger dimension than the right hand side, showing that there must be a nonzero element in the kernel.
    Suppose that $f\in P((q-1)n-1)$ is a polynomial whose projection to $P((q-1)n-1)/I((q-1)n-1)$ is nonzero in the kernel.
    It is clear that $\deg f < (q-1)n-1$.
    Also by definition, $f$ does not vanish on $V$ identically.

    We claim that $f$ vanishes on all lines in $\cL$, which will conclude the proof.
    For any line $\ell\in \cL$, let $(at+b)_{t\in \bar{\FF}}$ be any parametrization of the line with $a,b\in \FF_q^d$.
    Then $f(at+b)$ is a polynomial of degree less than $(q-1)n$ in $t$.
    
    For any $t_0\in \FF_q$ with $p=at_0+b\in \FF_q^d\backslash  \cP$, we know that $f\in \langle \fm_p^n,I\rangle$.
    Therefore we may choose $g_p\in I$ so that $f-g_p\in \fm_p^n$, which shows that $f(at+b)-g_p(at+b)$ has a root at $t_0$ with multiplicity at least $n$.
    Since $g_p$ vanishes identically on $V$ and thus on $\ell$, we know that $g_p(at+b)$ is the zero polynomial, and so $f(at+b)$ has a root at $t_0$ with multiplicity at least $n$.
    Now the number of $t_0\in \FF_q$ with $at_0+b\in \FF_q^d\backslash \cP$ is exactly $q-1$, which shows that $f(at+b)$ has at least $(q-1)n$ roots counted with multiplicities.
    This forces $f(at+b)$ to be the zero polynomial, as desired.
\end{proof}

\subsection{Estimates for Hilbert functions and Hilbert--Samuel functions}
To prove \cref{lem:key-parameter-counting}, it now suffices to choose $n$ large enough so that the inequality in \cref{lem:key-inequality} holds.
For $V=\bar{\FF}^d$, both sides can be explicitly computed.
However, in general, both sides can be hard to compute (especially when $V$ is not a complete intersection).
Instead of separately computing the Hilbert function and the Hilbert--Samuel functions, we will upper bound the sum of the Hilbert--Samuel functions with the Hilbert function evaluated at a different value.

\begin{lemma}\label{lem:bound-sum-Hilbert-Samuel}
    For any irreducible variety $V$ in $\bar{\FF}^d$ and any positive integer $n$, we have
    \[\sum_{p\in \FF^d_q\cap V}h_{p,V}(n)\leq h_V(q(n-1)+(q-1)d).\]
\end{lemma}
\begin{proof}
    Let $I$ be the defining ideal of $V$.
    It is clear that it suffices to prove the natural projection map
    \[P(q(n-1)+(q-1)d)/I(q(n-1)+(q-1)d)\to \bigoplus_{p\in \FF^d_q\cap V}\bar{\FF}[x_1,\ldots,x_d]/\langle \fm_p^n,I\rangle\]
    is surjective.
    This would follow immediately if we can show that
    \[\pi:P(q(n-1)+(q-1)d)\to \bigoplus_{p\in \FF_q^d}\bar{\FF}[x_1,\ldots,x_d]/ \fm_p^n\]
    is surjective, as $\bar{\FF}[x_1,\ldots,x_d]/\langle \fm_p^n,I\rangle$ is trivial if $p\not\in V$.

    To show that $\pi$ is surjective, first notice that
    \[\bar{\FF}[x_1,\ldots,x_d]\to \bigoplus_{p\in \FF_q^d}\bar{\FF}[x_1,\ldots,x_d]/ \fm_p^n\]
    is surjective as the projection of $(1-(x_1-p_1)^{q-1})^n\cdots (1-(x_d-p_d)^{q-1})^n$ to $\bar{\FF}[x_1,\ldots, x_d]/ \fm_{p'}^n$ is $1$ if $p'=p$ and $0$ if $p'\in \FF_q^d\backslash \{p\}$.
    Now set $z_i= x_i^q-x_i$ for any $i\in [d]$.
    Then by substituting $x_i^q=x_i+z_i$ iteratively, any polynomial in $\bar{\FF}[x_1,\ldots, x_d]$ can be written as a polynomial in $z_1,\ldots, z_d$ with coefficients in $\textup{span}_{\FF}\{x_1^{\alpha_1}\cdots x_d^{\alpha_d}\mid \alpha_1,\ldots, \alpha_d\in \{0,\ldots, q-1\}\}$.
    Any term that has degree at least $n$ in $z_1,\ldots, z_d$ is zero under the projections as $z_1,\ldots, z_d$ vanish at all points in $\FF_q^d$.
    Therefore we may simply discard all terms with degree at least $n$ in $z_1,\ldots, z_d$ while maintaining the projections.
    Expanding using $z_i = x_i^q-x_i$, the resulting polynomial has degree at most $q(n-1)+(q-1)d$ and thus lies in $P(q(n-1)+(q-1)d)$, which shows that $\pi$ is already surjective.
\end{proof}

Using \cref{lem:bound-sum-Hilbert-Samuel}, to prove the inequality in \cref{lem:key-inequality} for some $n$, we now just need to ensure that
\[\sum_{p\in \cP}h_{p,V}(n)>h_V(q(n-1)+(q-1)d)-h_V((q-1)n-1).\]
Therefore we need a lower bound on the Hilbert--Samuel function, an upper bound on the Hilbert function, and also an upper bound on how fast the Hilbert function can grow.
All those are standard facts in algebraic geometry, and we collect them below.

The lower bound on $h_{p,V}(n)$ essentially says that $V = \bar{\FF}^r$ minimizes $h_{p,V}(n)$ among all irreducible $r$-dimensional varieties. 
In fact, the equality holds whenever $p$ is a regular point of $V$.
\begin{lemma}\label{lem:bound-single-Hilbert-Samuel}
    If $V$ is an irreducible $r$-dimensional variety in $\bar{\FF}^d$ and $p\in V$, then
    \[h_{p,V}(n)\geq \binom{n+r-1}{r}.\]
\end{lemma}
\begin{proof}
    We will prove this by considering the tangent cone of $V$ at $p$, which is constructed explicitly below.
    For readers not familiar with the concept of tangent cones, it is worth thinking about the picture over $\RR$ where we take $t\to 0$ below.
    For our convenience, suppose that $p=0\in \bar{\FF}^d$.
    Also denote by $I$ the defining ideal of $V$.
    
    Let $W^o = \{(t,x)\in \bar{\FF}\times \bar{\FF}^d: t\neq 0, tx\in V\}$ and let $W$ be the closure of $W^o$ in $\bar{\FF}\times \bar{\FF}^d$.
    It is clear that $W^o\cong \bar{\FF}^{\times}\times V$ and so it is irreducible of dimension $r+1$.
    Therefore the same holds for $W$.
    Now $W\cap \{t=0\}$ must be $r$-dimensional by Krull's principal ideal theorem.
    The projection $C_{p,V}$ of $W\cap \{t=0\}$ to the second component is the tangent cone of $V$ at $p$.

    Since $C_{p,V}$ is $r$-dimensional, there must be $r$ of the coordinate functions $x_1,\ldots, x_d$ that are algebraically independent as functions on $C_{p,V}$.
    Without loss of generality, suppose that $x_1,\ldots, x_r$ are algebraically independent.
    To show $h_{p,V}(n)\geq \binom{n+r-1}{r}$, it suffices to show that for any $r$-variate polynomial $f$ with $\deg f\leq n-1$, if $f(x_1,\ldots, x_r)\in \langle\fm_p^n,I\rangle$ then $f\equiv 0$.
    
    Suppose for the sake of contradiction that $f$ is nonzero with degree at most $n-1$, yet $f(x_1,\ldots, x_r)\in \langle \fm_p^n,I\rangle$.
    Then we may write $f(x_1,\ldots, x_r) = g(x_1,\ldots, x_d)+h(x_1,\ldots, x_d)$ for some $g\in I$ and $h\in \fm_p^n$
    For any $i\in \ZZ_{\geq 0}$ let $f_i$ be the degree-$i$ part of $f$, and similarly for $g_i$.
    Then we know that $f_i(x_1,\ldots, x_r)=g_i(x_1,\ldots, x_d)$ for any $i\leq n-1$.
    Let $i_*$ be the minimum index with $f_{i_*}\not\equiv 0$.
    We will show that $f_{i_*}(x_1,\ldots, x_r)$ is identically zero on $C_{p,V}$, which will be a contradiction with the choice of $x_1,\ldots, x_r$.

    By the definition of $W^o$, we know that
    \[0=g(tx_1,\ldots, tx_d) = \sum_{i=0}^{\infty}t^ig_i(x_1,\ldots, x_d)\quad\forall (t,x)\in W^o.\]
    Since $g_i(x_1,\ldots, x_d) = f_i(x_1,\ldots, x_r)\equiv 0$ for any $i<i_*$, we can rewrite it as 
    \[\sum_{i=i^*}^{\infty}t^{i-i^*}g_i(x_1,\ldots, x_d)=0\quad\forall (t,x)\in W^o.\]
    Therefore this polynomial is identically zero on $W$ as well.
    Taking $t=0$, we see that $g_{i_*}(x_1,\ldots, x_d)$ is identically zero on $C_{p,V}$.
    However, $f_{i_*}(x_1,\ldots, x_r) = g_{i_*}(x_1,\ldots, x_d)$, and so we reach the desired contradiction.
\end{proof}

For the upper bound on $h_V(D)$, we use the following proposition proven by Sombra \cite{Som97}.
We refer the readers to \cite{Som97} for a proof using the Veronese embedding.

\begin{lemma}[{\cite[Proposition 10]{Som97}}]\label{lem:bound-Hilbert}
    If $V$ is an irreducible $r$-dimensional variety in $\bar{\FF}^d$, then
    \[h_V(D)\leq \deg V \cdot D^r+r.\]
\end{lemma}

We make a brief remark that for sufficiently large $D$, $h_V(D)$ becomes a polynomial of degree $r$ with leading coefficient $\frac{\deg V}{r!}$.
However, we need an upper bound that works even before $h_V(D)$ begins to behave polynomially.
We also note that Chardin \cite{Cha89} improved this upper bound to $\deg V \binom{D+r}{r}$, although the proof requires more background in algebraic geometry and the improved bound is not necessary for our application.
Chardin's upper bound essentially states that $r$-flats have the largest Hilbert function per degree.

Finally, we will use the following simple inequality to bound the growth rate of Hilbert function.
Although the growth of Hilbert function can be controlled more precisely (see, for example, \cite{Sta78} for a detailed account), we opt for the weaker bound that is sufficient and easier to prove.

\begin{lemma}\label{lem:bound-Hilbert-growth}
    If $V$ is an irreducible variety in $\bar{\FF}^d$ and $D_1\geq D_2$ are two positive integer, then
    \[\frac{h_V(D_1)}{\binom{D_1+d}{d}}\leq \frac{h_V(D_2)}{\binom{D_2+d}{d}}.\]
\end{lemma}
\begin{proof}
    We will show that
    \[\frac{h_V(D)}{\binom{D+d}{d}}\geq\frac{h_V(D+1)}{\binom{D+d+1}{d}}\]
    for each $D\in \ZZ_{\geq 0}$.
    It suffices to show that 
    \[(D+d+1)h_V(D)\geq (D+1)h_V(D+1).\]
    Let $I$ be the defining ideal of $V$.
    For our convenience, homogenize all polynomials in $I(D)$ as a homogenous degree-$D$ polynomial in $x_0,\ldots, x_d$.
    Call the resulting vector space $\Tilde{I}(D)$.
    Let $M(D)=\{x_0^{\alpha_0}\cdots x_d^{\alpha_d}:\sum_{i=0}^{d}\alpha_i= D\}$ be the collection of monomials of degree at most $D$.
    Also let $\prec$ be the ordering on the monomials given by the lexicographical order on the exponents $(\alpha_0,\ldots, \alpha_d)$.
    Let $B(D)\subseteq M(D)$ be the monomials so that no polynomials in $\Tilde{I}(D)$ have it as its largest monomial with respect to $\prec$.
    Then it is clear that $\abs{B(D)} = h_V(D)$, and it suffices to show that $(D+d+1)\abs{B(D)}\geq (D+1)\abs{B(D+1)}$.

    Consider a weighted bipartite graph $G=(B(D)\sqcup B(D+1),E)$ defined as follows: for any $x_0^{\alpha_0}\cdots x_n^{\alpha_n}\in B(D+1)$ and any $i=0,\ldots, d$, if $\alpha_i>0$, draw an edge from $x_i^{-1}x_0^{\alpha_0}\cdots x_n^{\alpha_n}$ to $x_0^{\alpha_0}\cdots x_n^{\alpha_n}$ with weight $\alpha_i$.
    First, we need to make sure that $x_i^{-1}x_0^{\alpha_0}\cdots x_n^{\alpha_n}\in B(D)$ in order for it to be well-defined.
    Otherwise, there exists $f\in \Tilde{I}(D)$ with $x_i^{-1}x_0^{\alpha_0}\cdots x_n^{\alpha_n}$ being its leading monomial with respect to $\prec$.
    However, $x_if\in \Tilde{I}(D+1)$ then has $x_0^{\alpha_0}\cdots x_n^{\alpha_n}$ as its leading monomoial, which is a contradiction.
    Therefore $G$ is a well-defined weighted bipartite graph.

    It is clear that the sum of the weights of all edges incident to any monomial in $B(D+1)$ is exactly $D+1$.
    On the other hand, the sum of the weights of all edges incident to any monomial $x_0^{\alpha_0}\cdots x_d^{\alpha_d}$ in $B(D)$ is at most $(\alpha_0+1)+\cdots +(\alpha_d+1) = D+d+1$.
    Therefore 
    \[(D+d+1)\abs{B(D)}\geq \sum_{e\in E}w(e) = (D+1)\abs{B(D+1)},\]
    as desired.
\end{proof}

We can now prove \cref{lem:key-parameter-counting} and thus \cref{thm:nikodym-upper}.

\begin{proof}[Proof of \cref{lem:key-parameter-counting}]
    Recall that we are given an irreducible $r$-dimensional variety $V$ in $\bar{\FF}^d$ with an induced matching $(\cP,\cL)$ contained in $V$.
    Let $C_d$ be some large constant depending only on $d$ that will be chosen later.

    We first deal with the edge case $\abs{\cP}< C_dq^{r-1}\deg V$.
    In this case, $q^{r+1}\deg V/\abs{\cP}\gtrsim_d q^2$, and so it suffices to find a polynomial of degree $q^2+q$ that vanishes on all lines in $\cL$.
    In fact, we can even find a polynomial of degree $q^2+q$ vanishing on all lines in $\FF_q^d$ that is not identically zero on $V$.
    Since $V$ is at least $2$-dimensional, among $x_1,\ldots,x_n$ there are at least two of them that are algebraically independent as functions on $V$.
    Without loss of generality, assume that $x_1$ and $x_2$ are algebraically independent.
    Then we may take $f = (x_2^q-x_2)\prod_{t\in \FF_q}((x_1+tx_2)^q-(x_1+tx_2))$.
    On the $(x_1,x_2)$-plane, this is simply the product of the linear functions defining the $q^2+q$ lines in $\FF_q^2$.
    Since the projection of any line in $\FF_q^d$ to the first two coordinates is contained in a line in $\FF_q^2$, $f$ vanishes on all lines in $\FF_q^d$.
    As $x_1$ and $x_2$ are algebraically independent as functions on $V$, we know that $f$ is not identically zero on $V$.
    
    Now suppose that $\abs{\cP}\geq Cq^{r-1}\deg V$.
    By \cref{lem:key-inequality}, it suffices to show that there is a choice of a positive integer $n\lesssim_d q^r\deg V/\abs{\cP}$ so that
    \[\sum_{p\in (\FF^d_q\backslash \cP)\cap V}h_{p,V}(n)<h_V((q-1)n-1).\]
    By \cref{lem:bound-sum-Hilbert-Samuel} and \cref{lem:bound-single-Hilbert-Samuel}, the left hand side can be upper bounded by
    \[h_V(q(n-1)+(q-1)d))-\sum_{p\in \cP}h_{p,V}(n)\leq h_V(q(n-1)+(q-1)d)- \abs{\cP}\binom{n+r-1}{r}.\]
    By \cref{lem:bound-Hilbert-growth}, we have
    \[h_V(q(n-1)+(q-1)d)\leq \frac{\binom{q(n-1+d)}{d}}{\binom{(q-1)n+d-1}{d}}h_V((q-1)n-1).\]
    Let $C'_d>0$ be some constant depending on $d$ so that $(1+x)^d\leq 1+C'_dx$ for all $x\in [0,d]$.
    By expanding the binomial coefficients, we may bound
    \begin{align*}
        \frac{\binom{q(n-1+d)}{d}}{\binom{(q-1)n+d-1}{d}}\leq \,&\left(\frac{qn+(q-1)(d-1)}{(q-1)n}\right)^d \\=\,&\left(1+\frac{n+(q-1)(d-1)}{(q-1)n}\right)^d\\\leq\,& 1+C'_d\left(\frac{1}{q-1}+\frac{d-1}{n}\right).
    \end{align*}
    
    Therefore by \cref{lem:bound-Hilbert},
    \[h_V(q(n-1)+(q-1)d))\leq h_V((q-1)n-1)+(d+1)C_d'\deg V \left(\frac{1}{q-1}+\frac{d-1}{n}\right)((q-1)n)^r.\]
    It thus suffices to pick $n$ so that
    \[(d+1)C_d'\deg V \left(\frac{1}{q-1}+\frac{d-1}{n}\right)((q-1)n)^r\leq \frac{\abs{\cP}}{r!}n^r\]
    as the right hand side is less than $\abs{\cP}\binom{n+r-1}{r}$.
    Therefore by chooseing $C_d=2\cdot (d+1)!\cdot C_d'$, we have
    \[(d+1)C_d'\deg V\cdot \frac{1}{q-1}\cdot ((q-1)n)^r\leq \frac{\abs{\cP}}{2\cdot r!}n^r,\]
    and so we just need to pick $n$ so that
    \[(d^2-1)C_d'\deg V \cdot (q-1)^r n^{r-1}\leq \frac{\abs{\cP}}{2\cdot r!}n^r.\]
    It is then easy to verify that any $n\geq 2\cdot (d+2)!\cdot C_d' \cdot q^r\deg V/\abs{\cP}$ satisfies the inequality, as desired.
\end{proof}

\section{Lower Bound}
\label{sec:lower}
In this section, we prove \cref{thm:nikodym-lower}, which states that for prime $q$, we have
$$\IM^{\times}(d, q) \geq q^{d - 2^{1 - d} - o(1)}.$$

\subsection{Proof Overview} Our construction stems from a connection between independent sets in the Paley graph and induced matchings, dating back to work of Sz{\H{o}}nyi's \cite{Szonyi1992} on minimal blocking sets in $\FF_q^2$. We give a reproduction of Sz{\H{o}}nyi's construction below.

Let $q$ be a prime power congruent to $1$ modulo $4$. An independent set $I$ in the Paley graph over $\FF_q$ is a set $I \subseteq\FF_q$ whose pairwise differences are not squares; we call such a set \emph{square--difference--free}. Given a square--difference--free set $I \subseteq\FF_q$, we define the point set
$$\cP = \{(x, y) \in \FF_q^2 : 2y - x^2 \in I\}.$$
and the line set
$$\ell_{(x_0, y_0)} : y - y_0 = x_0 (x - x_0), \quad \mathcal{L} = \{\ell_{(x_0, y_0)} : (x_0, y_0 ) \in \cP\}.$$
Note the lines are tangent lines to the hyperbola $2y - x^2 = c.$

Then we claim that $(\cP, \cL)$ is an induced matching. Indeed, if $(x_0, y_0), (x_1, y_1)$ are distinct elements of $\cP$ such that $(x_1, y_1) \in \ell_{(x_0, y_0)} $, then we have
$$y_1 - y_0 = x_0 (x_1 - x_0)$$
which gives
$$(2y_0 - x_0^2) - (2y_1 - x_1^2) = (x_0 - x_1)^2.$$
The left hand side is the difference between two elements of $I$. Since $I$ is square--difference--free, we must have $x_0 - x_1 = 0$, which gives $y_0 - y_1 = 0$ by the first equation, contradiction. Therefore, $(\cP, \cL)$ is an induced matching.

Thus we have shown that
$$\IM(2, q) \geq q \cdot |I|.$$
When $q = p^2$ is a perfect square, taking a scalar multiple of $\FF_p \subseteq\FF_q$ gives $I$ of size $q^{1/2}$, yielding the tight bound $\IM(2, q) \geq q^{3/2}$. Unfortunately, when $q$ is a prime, the best known construction \cite{GR90, Montgomery71} yield only $I$ of size $\Omega(\log q \log\log q)$. Thus, this method currently only gives a logarithmic improvement over the trivial bound $q$.

The first crucial idea towards better bounds is to work over \emph{the integers} instead of directly working in finite fields. Hunter, Pohoata, Verstraete and Zhang \cite{HPVZ} took a square-difference-free subset $I$ of $\{1, 2, \cdots, \floor{0.1 q}\} \subseteq\mathbb{Z}$, and 
$$\cP = \{(x, y) \in \FF_q^2 : 2y - x^2 \in I, |y| \leq 0.1 q, |x| \leq 0.1 \sqrt{q}\}.$$
Here the bounds $0.1q$ and $0.1\sqrt{q}$ prevent wrap-around issues when going from $\ZZ$ to $\FF_q \cong \ZZ / q \ZZ$. Taking the same $\cL$, we can check that $(\cP, \cL)$ is an induced matching in $\FF_q^2$. We can choose a suitable $I$ such that
$$|\cP| \gtrsim \sqrt{q} \abs{I}.$$
Over $\mathbb{Z}$, Ruzsa \cite{Ruzsa1984} and more recent work by Beigel and Gasarch \cite{BG08}, by Lewko \cite{Lewko2015} and by Krachun \cite{Krachun2026} show that we can construct square--difference--free sets $I \subseteq\{1, 2, \cdots, N\}$ with $|I| \geq N^{0.75}$. This gives the first polynomial improvement over the trivial bound for prime $q$
$$\IM(2, q) \gtrsim q^{1.25}.$$
However, this method has two limitations. Firstly, it does not give a bound on $\IM^{\times}(2, q)$, since $\cP$ is not a product set. Secondly, recent work by OpenAI \cite{OAI26} shows that all square-difference-free sets $I \subseteq\{1,2,\cdots, N\}$ satisfy $|I| \lesssim N^{1 - c}$ for some absolute constant $c >0$, meaning that the construction cannot reach the optimal exponent $3/2$. 

It is more difficult to carry out a similar construction in higher dimensions. Hunter et. al. \cite{HPVZ} use a sophisticated lift of Ruzsa's construction of sets with no $k$--th power difference \cite{Ruzsa1984}, to obtain
$$\IM(d, q) \geq q^{d - \epsilon_d - o(1)}$$
for some constant $\epsilon_d \lesssim (\log d)^{-1}$. This significantly improves the previously known bounds of the form $q^{d - 1 + o(1)}$, but does not give the optimal bound.

The second crucial idea, due to Pohoata \cite{Pohoata}, is to work over \emph{the ring of integers $\cO_K$ of a totally real number field $K$}, rather than staying the integers. In $\cO_K$, the codimension-one sublattice of \emph{trace zero elements} is a square-difference-free subset. Carrying out a similar construction using this set, Pohoata resolved the minimal distance problem in dimension $2$. Furthermore, Pohoata used this construction to show that, along an infinite sequence of primes $q$, we have
$$\IM(2, q) \geq q^{3/2 - o(1)}.$$
Here we first give a simple variation of Pohoata's construction which works for all primes $q$ and gives a product induced matching
$$\IM^{\times}(2, q) \geq q^{3/2 - o(1)},$$
establishing Theorem~\ref{thm:nikodym-lower} in dimension $2$. Then we generalize this construction to show Theorem~\ref{thm:nikodym-lower} in all dimensions. It turns out that working with square roots of positive integers bypasses all the difficulty of Hunter et. al. \cite{HPVZ}. Instead, the new idea is a digit decomposition in the first coordinate to make it perform the role of several coordinates at once.
\subsection{The construction in dimension $2$}

Here we describe our construction in dimension $2$, which is a small modification of Pohoata's construction in \cite{Pohoata}. This construction also serves as an introduction to the number-theoretic tools we need for the general case. 

The construction in \cite{Pohoata} uses the language of totally real number fields. Here we present the construction using more elementary language. We fix coprime, square-free integers $p_1, \cdots, p_m$, and consider the ring
$$\cO = \ZZ[\sqrt{p_1}, \cdots, \sqrt{p_m}]$$
($\cO$ is a subring of the ring of integers of the totally real number field $K = \QQ(\sqrt{p_1}, \cdots, \sqrt{p_m})$). Let $h = 2^m$ (this is the extension degree of $K$). If $r_1, \cdots, r_h$ denote the products of all subsets of $p_1, \cdots, p_m$, then each element of $\cO$ can be written uniquely as
$$a_1 \sqrt{r_1} + \cdots + a_h \sqrt{r_h}$$
with integer coefficients $a_1, \cdots, a_h$.

For each choice of signs $\iota_1, \cdots, \iota_m \in \{\pm 1\}$, we have an automorphism of $\cO$ by sending $\sqrt{p_i}$ to $\iota_i \sqrt{p_i}$. We number the automorphisms $\sigma_1, \cdots, \sigma_h : \cO \to \cO$. Then we can define the \emph{trace} map 
$$\tr(x) = \sigma_1(x) + \cdots + \sigma_h(x)$$
and the \emph{norm} map
$$N(x) = \prod_{i = 1}^h \sigma_i(x).$$
We note two facts about the trace and the norm that can be quickly checked.

\textbf{Fact 1. }For any element $x$ in $\cO$, we have $\tr(x) \in \ZZ$ and $N(x) \in \ZZ$. This is because $\tr(x)$ and $N(x)$ are both fixed by all the conjugations $\sigma_1,\ldots, \sigma_h$.

\textbf{Fact 2. }If an element $x \in \cO$ is a nonzero square in $\cO$, then we have $\tr(x) > 0$. Indeed, if $x = y^2$, then
$$\tr(x) = \sigma_1(y)^2 + \cdots + \sigma_h(y)^2$$
and every term is positive.

Finally, let $q$ be a prime number such that $p_i$ are quadratic residues modulo $q$. Then we can find square roots $s_i^2 = p_i$ in $\F_q$, so we have a \emph{quotient map} $\cO \to \FF_q$ defined by sending $\sqrt{p_i}$ to $s_i$. This is a ring homomorphism; for $x \in \cO$, let $\bar{x}$ denote the image of this homomorphism. The final fact we need is

\textbf{Fact 3. }If $x\in\cO$ satisfies $\bar{x}=0$, then $q\mid N(x)$. In particular, the quotient map $\cO\to\FF_q$ is injective on the ``box''
$$\Lambda(R) = \{x \in \cO : x = a_1 \sqrt{r_1} + \cdots + a_h \sqrt{r_h}, a_i \in [-R, R]\}$$
whenever $R<q^{1/h}/(2hP)$ with $P=\prod_{i=1}^m p_i$. Consequently, for $x\in\Lambda(R)$, $\bar{x}=0$ implies $x=0$.

To see Fact 3, the product defining $N(x)$ includes $x$ itself, so $\bar{x}=0$ implies $\overline{N(x)}=0$. Since $N(x)$ is an integer by Fact 1, we have $q\mid N(x)$.

For the injectivity claim, suppose that $x,x'\in\Lambda(R)$ satisfy $\bar{x}=\bar{x}'$. The first assertion gives $q\mid N(x-x')$. On the other hand, $\abs{\sigma_i(x-x')}\leq2hPR$ for every $i$.
Hence, by multiplying over all $\sigma_i$, we have $\abs{N(x-x')}\leq(2hPR)^h<q$. This implies that $N(x-x')=0$, and thus $x=x'$. The special case follows by taking $x'=0$.

\begin{lemma}
\label{lem:number-field-construction-2d}
Fix $\cO=\ZZ[\sqrt{p_1},\ldots,\sqrt{p_m}]$ as above, and let $h=2^m$.
Then there is a constant $c_{\cO} > 0$ such that, whenever $q$ is an odd prime for which every $p_i$ is a nonzero quadratic residue, there is a product induced matching $(\cP, \cL)$ in $\FF_q^2$ such that
\begin{equation}\label{eq:fixed-bound-2d}
  |\cP|\geq c_{\cO} q^{3/2-2/h} .
\end{equation}
\end{lemma}
\begin{proof}
Since we can always find such a matching with $|\cP| = 1$, we may assume that $q$ is sufficiently large relative to $\cO$. Fix the reduction map $\cO\to\FF_q$ described above.

Take $R = q^{1/h}/(10h^2P^2)$. We want subsets $X$ and $Y$ of $\cO$ with three properties:
\begin{enumerate}
    \item $X \subseteq\Lambda(\sqrt{R})$, $Y \subseteq\Lambda(R)$;
    \item $\tr(x^2)$ is constant for each $x \in X$;
    \item $\tr(y)$ is constant for each $y \in Y$.
\end{enumerate}
Given such $X$, $Y$, let $\bar{X}$ and $\bar{Y}$ be the image of $X$ and $Y$ under the quotient map $\cO \to \FF_q$. Our point set and line set are
$$\cP = \bar{X} \times \bar{Y} \subseteq(\FF_q)^2,$$
$$\ell_{(\bar{x}_0,\bar{y}_0)} : y-\bar{y}_0=\bar{x}_0(x-\bar{x}_0), \quad \cL=\{\ell_p:p\in\cP\}.$$
Note that the choice of line set is the same as the Paley construction we described before. We claim that this is an induced point-line matching. If not, there exist distinct $(x_0, y_0)$ and $(x_1, y_1)$ in $X \times Y$ such that we have
$$\bar{y}_1-\bar{y}_0=\bar{x}_0(\bar{x}_1-\bar{x}_0) \quad \text{in $\FF_q$}.$$
In other words, we have $\bar{\alpha}=0$ where
$$\alpha = y_1 - y_0 - x_0 (x_1 - x_0).$$
We first argue that $\alpha = 0$; this is the ``wrap-around'' issue resolved by our requirement (1). Indeed, for each $i \in [h]$, we have
$$\sigma_i(\alpha) = \sigma_i(y_1) - \sigma_i(y_0) - \sigma_i(x_0) \sigma_i(x_1 - x_0).$$
By property (1) and the definition of $\Lambda$, we have
$$\abs{\sigma_i(y_0)}, \abs{\sigma_i(y_1)} \leq hPR, \qquad \abs{\sigma_i(x_0)}, \abs{\sigma_i(x_1)} \leq hP\sqrt{R}.$$
By triangle inequality, we have
$$\abs{\sigma_i(\alpha)} \leq 2hPR+2h^2P^2R\leq4h^2P^2R<q^{1/h}.$$
Taking the product over $i$, the norm $N(\alpha)$ satisfies
$$\abs{N(\alpha)} = \prod_{i = 1}^h \abs{\sigma_i(\alpha)} < q.$$
On the other hand, since $\bar{\alpha}=0$, we have $q | N(\alpha)$. We conclude that $N(\alpha) = 0$ and thus $\alpha = 0$, as desired.

Therefore, we have
\begin{equation}
\label{eq:making-parabola}
 y_1 - y_0 - x_0 (x_1 - x_0) = 0     
\end{equation}
not only in $\FF_q$, but also in $\cO$. Now take the trace of both sides to get
$$\tr(y_1 - y_0 - x_0 (x_1 - x_0)) = 0.$$
By property (3), we have
$$\tr(y_1 - y_0) = 0.$$
By property (2), we have
$$2\tr(x_0 (x_1 - x_0)) = \tr(x_0^2 - x_1^2 + 2x_0 (x_1 - x_0)) = \tr(-(x_0 - x_1)^2).$$
Hence, we have $\tr(-(x_0 - x_1)^2) = 0$. By Fact 2, this only happens if $x_0 = x_1$ (in $\cO$). Substituting back into $y_1 - y_0 - x_0 (x_1 - x_0) = 0$ gives $y_0 = y_1$, so $(x_0, y_0) = (x_1, y_1)$, which is a contradiction. We conclude that $(\cP, \cL)$ is a product point-line matching. 

By Fact 3, the map $\cO\to\FF_q$ is injective on $\Lambda(R)$, which contains both $X$ and $Y$ for $R\geq1$. Hence we have $|\bar{X}|=|X|$ and $|\bar{Y}|=|Y|$, and thus
$$\IM^{\times}(2, q) \geq |\cP| = |X| |Y|.$$
It remains to choose $X$ and $Y$ that satisfy the three properties. We use pigeonholing: for each $x \in \Lambda(\sqrt{R})$, we have
$$\tr(x^2) = \sum_{i = 1}^h \sigma_i(x)^2 \in [0, h^3P^2R].$$
Furthermore, by Fact 1, we have $\tr(x^2) \in \ZZ$. Therefore, $\tr(x^2)$ takes at most $h^3P^2R + 1$ values, thus we can choose $X \subseteq\Lambda(\sqrt{R})$ satisfying property (2) with size
$$\abs{X} \geq \frac{\abs{\Lambda(\sqrt{R})}}{h^3P^2R + 1}.$$
Similarly, for each $y \in \Lambda(R)$, we have
$$\tr(y) = \sum_{i = 1}^h \sigma_i(y) \in [-h^2PR,h^2PR].$$
Therefore, $\tr(y)$ takes at most $2h^2PR + 1$ values, thus we can choose $Y \subseteq\Lambda(R)$ satisfying property (3) with size
$$\abs{Y} \geq \frac{\abs{\Lambda(R)}}{2h^2PR + 1}.$$
We thus have
$$\IM^{\times}(2, q) \geq \frac{\abs{\Lambda(\sqrt{R})}}{h^3P^2R + 1} \cdot \frac{\abs{\Lambda(R)}}{2h^2PR + 1}.$$
Finally, $|\Lambda(T)|=(2\floor{T}+1)^h$ gives, for large $q$ relative to $\cO$ and with $R=q^{1/h}/(10h^2P^2)$,
$$\IM^{\times}(2, q) \geq \frac{\abs{\Lambda(\sqrt{R})}}{h^3P^2R + 1} \cdot \frac{\abs{\Lambda(R)}}{2h^2PR + 1}
\gtrsim_{\cO} R^{3h/2-2}\gtrsim_{\cO}q^{3/2-2/h},$$
as desired.
\end{proof}
It remains to find finitely many choices of $p_1,\ldots,p_m$ such that \cref{lem:number-field-construction-2d} can be applied for every sufficiently large prime $q$. We provide a self-contained proof here, though this fact is very classical.
\begin{proposition}
    \label{prop:number-field-exists}
    For each positive integer $m$, there exists a finite family $\cA_m$ of tuples $(p_1,\ldots,p_m)$ of pairwise coprime, square-free integers greater than $1$ such that, for all but finitely many primes $q$, at least one tuple has every $p_i$ a nonzero quadratic residue modulo $q$.
\end{proposition}
\begin{proof}
Choose $2m$ distinct odd primes, grouped into pairs $(a_j,b_j)$ for $1\leq j\leq m$. Consider the finite family
\begin{equation}\label{eq:family}
  \cA_m=\left\{(p_1,\ldots,p_m):p_j\in\{a_j,b_j,a_jb_j\}\right\}.
\end{equation}
Every tuple in this family consists of pairwise coprime, square-free integers greater than $1$.

Let $q$ be an odd prime not among the finitely many primes used in \eqref{eq:family}. For each $j$, the two Legendre symbols
\[
  \left(\frac{a_j}{q}\right),\,\left(\frac{b_j}{q}\right)
\]
belong to $\{\pm1\}$. Among these two signs and their product, at least one equals $+1$. We may therefore choose $p_j\in\{a_j,b_j,a_jb_j\}$ such that $(p_j/q)=1$, as desired.
\end{proof}

Combining \cref{lem:number-field-construction-2d} with \cref{prop:number-field-exists} gives that $\IM^{\times}(2,q)\geq q^{3/2-o(1)}$ when $q$ is prime.
\subsection{The construction in higher dimensions}
When generalizing the above construction to higher dimensions, the main difficulty is resolving the wraparound issue. In dimension $2$, the slope of the $y$-coordinate is proportional to $x$, meaning that we must take $x \in \Lambda(\sqrt{R})$ and lose an exponent of $1 / 2$.

To get around this, we regard the last $(d - 1)$ coordinates as the ``$y$-coordinates'', and the first coordinate as the $x$-coordinate. The idea is to choose the slopes of the $y$-coordinates depending on a certain \emph{digit decomposition} $x = \overline{x_1 \cdots x_{d - 1}}$ by writing $x$ in a certain base. The slope of the first $y$-coordinate will be $x_1$, which is much smaller than $x$. If some $x' = \overline{x_1' \cdots x_{d - 1}'}$ lies on this line, then a similar argument as before, applied to the first $y$-coordinate, forces $x_1 = x_1'$. We then move on to the second coordinate, whose slope is $x_2$. We allow $x_2$ to be larger than $x_1$, but $x_1 = x_1'$ forces $x' - x$ to be smaller, canceling out the loss, so we can apply a similar argument to the second $y$-coordinate. Iterating this argument gives the desired construction.

We make this precise by defining the digit decomposition in $\cO$.

\begin{lemma}[Mixed-digit representation]\label{lem:digits}
Let $\cO$ be as above, let $k\geq1$, and let $R_1,\ldots,R_k$ be positive integers. Define
\[
  D_i= \prod_{j = i + 1}^k R_j\quad(0\leq i\leq k - 1), \quad
  D_k = 1.
\]
Then the \emph{digit map}
\[
  \pi : \prod_{i=1}^k\Lambda((R_i-1)/2)\longrightarrow \cO,
  \qquad
  (w_1,\ldots,w_k)\longmapsto\sum_{i=1}^kD_iw_i,
\]
is injective.
\end{lemma}

\begin{proof}
Suppose that two digit vectors $w$ and $w'$ have the same image, and put $\beta_i=w_i-w_i'$. Then
$$\sum_{i=1}^k D_i\beta_i=0.$$
Reducing each coefficient in the basis $\sqrt{r_1},\ldots,\sqrt{r_h}$ modulo $R_k$, we see that every coefficient of $\beta_k$ is divisible by $R_k$. Each such coefficient has absolute value at most $R_k-1$, so $\beta_k=0$. Dividing by $R_k$ and repeating proves that $\beta_i=0$ for all $i$.
\end{proof}

The next lemma generalizes \cref{lem:number-field-construction-2d} to higher dimensions.

\begin{lemma}
\label{lem:number-field-construction-anyd}
Fix $\cO=\ZZ[\sqrt{p_1},\ldots,\sqrt{p_m}]$ as above, let $h=2^m$, and let $d\geq2$.
Then there is a constant $c_{\cO,d}>0$ such that, whenever $q$ is an odd prime for which every $p_i$ is a nonzero quadratic residue, there is a product induced matching $(\cP,\cL)$ in $\FF_q^d$ such that
\begin{equation}\label{eq:fixed-bound-anyd}
  |\cP|\geq c_{\cO,d} q^{d-2^{1-d}-(d+1)/h} .
\end{equation}
\end{lemma}
\begin{proof}
We may assume that $q$ is sufficiently large relative to $\cO$ and $d$. Fix the reduction map $\cO\to\FF_q$ described above.

We first choose the digit decomposition. Set $k = d - 1$ and take $R = q^{1/h}/(10h^2P^2)$. Let 
$$R_i = \floor{R^{2^{i - d}}}, \quad i = 1, 2, \cdots, k.$$
We may assume that $R$ is so large that $R_i > 1$ for each $i$. This choice of $R_i$ ensures that
\begin{equation}
\label{eq:why-R}
R_i D_{i - 1} \leq R^{2^{i - d}} \cdot R^{2^{i - d}}  \cdot R^{2^{i + 1 - d}} \cdots R^{2^{-1}} = R. 
\end{equation}
Let $\pi$ be the injection in \cref{lem:digits}
$$\pi : \prod_{i=1}^k\Lambda((R_i-1)/2)\longrightarrow \cO,
  \qquad
  (w_1,\ldots,w_k)\longmapsto\sum_{i=1}^kD_iw_i.$$

We now take subsets $X$ and $Y$ of $\cO$ with three properties:
\begin{enumerate}
    \item $Y \subseteq\Lambda(R)$, and $X \subseteq \pi(W)$ where 
    $$W = \prod_{i=1}^k\Lambda(R_i/(4dh^2P));$$ 
    \item $\tr(x^2)$ is constant for each $x \in X$;
    \item $\tr(y)$ is constant for each $y \in Y$.
\end{enumerate}
Since $R_i\geq2$, we have $R_i/(4dh^2P)\leq(R_i-1)/2$, so $W$ lies in the domain of $\pi$. Note that
\[X\subseteq \sum_{i=1}^{k}D_{i}\cdot \Lambda(R_i/(4dh^2P)) \subseteq \sum_{i=1}^{k}\Lambda(D_iR_i/(4dh^2P)) \subseteq \Lambda(R/(4h^2P))\]
as $D_iR_i < R_iD_{i-1} \leq R$.
Therefore Fact 3 shows that reduction to $\FF_q$ is injective on both $X$ and $Y$.

Given such $X$, $Y$, let $\bar{X}$ and $\bar{Y}$ be the image of $X$ and $Y$ under the quotient map $\cO \to \FF_q$. Our point set is
$$\cP = \bar{X} \times (\bar{Y})^{d - 1} \subseteq(\FF_q)^d.$$
For $(\bar{x}, \bar{y}_1, \cdots, \bar{y}_{d - 1}) \in \cP$, let $x\in X$ be the unique preimage of $\bar{x}$. Take $w \in W$ satisfying $\pi(w) = x$, whose choice is unique by Lemma~\ref{lem:digits}, and let $\bar{w}_i$ be the image of $w_i$ in $\FF_q$. Then we define the associated line as
$$\ell_{(\bar{x}, \bar{y}_1, \cdots, \bar{y}_{d - 1})} = \{(\bar{x} + t, \bar{y}_1 + t \bar{w}_1, \cdots, \bar{y}_{d - 1} + t \bar{w}_{d - 1}) : t \in \FF_q\}$$
and finally
$$\cL = \{\ell_p : p \in \cP\}.$$

We now show that $(\cP, \cL)$ is an induced point-line matching. 
Suppose, to the contrary, that there exist distinct $p = (\bar{x}, \bar{y}_1, \cdots, \bar{y}_{d - 1})$ and $p' = (\bar{x}', \bar{y}_1', \cdots, \bar{y}_{d - 1}')$ in $\bar{X} \times \bar{Y}^{d - 1}$ with $p' \in \ell_p$. Defining $w_i, \bar{w}_i, w'_i, \bar{w}_i'$ as above, we have
$$\bar{y}_i' - \bar{y}_i = \bar{w}_i (\bar{x}' - \bar{x}) \quad \text{in $\FF_q$}$$
for every $i\in [k]$.
In other words, we have
$$\alpha_i=y_i'-y_i-w_i(x'-x),\qquad \bar{\alpha}_i=0,\quad \forall i\in[k].$$
If $x'=x$, then $\bar{y}_i'=\bar{y}_i$ for each $i$, so $p'=p$, a contradiction. Therefore $x'\neq x$, and we can choose the minimum $i_*$ such that $w_{i_*}'\neq w_{i_*}$.

We first show that $\alpha_i=0$ for every $i\leq i_*$. By the minimality of $i_*$ and the definition of $\Lambda$, for every $s\in[h]$ we have
\[
|\sigma_s(x'-x)|
\leq\sum_{j=i_*}^k D_j\,|\sigma_s(w_j'-w_j)|
\leq\sum_{j=i_*}^k\frac{D_jR_j}{2dh}
\leq\frac{D_{i_*-1}}{2h},
\]
where we use $D_jR_j=D_{j-1}\leq D_{i_*-1}$. Thus, for $i\leq i_*$ and every $s \in [h]$,
\[
|\sigma_s(\alpha_i)|
\leq2hPR+\frac{R_i}{4dh}\cdot\frac{D_{i_*-1}}{2h}
\leq2hPR+\frac{R}{8dh^2}<3hPR<q^{1/h},
\]
using $R_iD_{i_*-1}\leq R_{i_*}D_{i_*-1}\leq R$. By Fact 3, $\bar{\alpha}_i=0$ implies $q\mid N(\alpha_i)$, while we have $|N(\alpha_i)|<q$. Thus $\alpha_i=0$.

Now by the assumptions on $X$ and $Y$, we have that for any $i<i_*$,
\begin{equation}\label{eq:i-less-than-istar}
    0=\tr(\alpha_i) = \tr(\alpha_i-(y_i'-y_i))=-\tr(w_i(x'-x)).
\end{equation}
Moreover,
\begin{equation}\label{eq:i-equal-to-istar}
    0=2D_{i_*}\tr(\alpha_{i_*}) = \tr(2D_{i_*}\alpha_{i_*}-2D_{i_*}(y_{i_*}'-y_{i_*})+(x'^2-x^2)) = \tr((x'-x)(x'+x-2D_{i_*}w_{i_*})).    
\end{equation}
Therefore by summing \cref{eq:i-equal-to-istar} and $2D_i$ times \cref{eq:i-less-than-istar} for $i<i_*$, we get
\[0=\tr\left((x'-x)\left(x'+x-2D_{i_*}w_{i_*}-\sum_{i=1}^{i_*-1}2D_iw_i\right)\right).\]
Let $\tau = \sum_{j=i_*+1}^{k}D_jw_j$  and $\tau' = \sum_{j=i_*+1}^kD_jw_j'$ be the tails of $x$ and $x'$.
Since $D_jR_j\leq D_{i_*}$ for $j>i_*$, we have $\tau,\tau'\in\Lambda(D_{i_*}/(4h^2P))$, and hence $|\sigma_s(\tau)|,|\sigma_s(\tau')|\leq D_{i_*}/(4h)$ for every $s\in[h]$.
By the minimality of $i_*$, we have $x'-x = D_{i_*}(w_{i_*}'-w_{i_*})+\tau'-\tau$ and also $x'+x =D_{i_*}(w_{i_*}'+w_{i_*})+(\tau'+\tau)+ \sum_{i=1}^{i_*-1}2D_iw_i$.
Plugging this in, we get
\[0 = \tr\left(\left(D_{i_*}(w_{i_*}'-w_{i_*})+\tau'-\tau\right)\left(D_{i_*}(w_{i_*}'-w_{i_*})+\tau'+\tau\right)\right).\]
Intuitively, we shall think of $D_{i_*}^2(w_{i_*}'-w_{i_*})^2$ as the ``leading term'' and bound the remaining terms. Write $D=D_{i_*}$ and $\delta=w_{i_*}'-w_{i_*}$. For every sign change $\sigma_s$ with $s\in[h]$, we have
\begin{align*}
&\left|\sigma_s\left((D\delta+\tau'-\tau)(D\delta+\tau'+\tau)\right)-D^2\sigma_s(\delta)^2\right|\\
&\qquad\leq 2D|\sigma_s(\tau')\sigma_s(\delta)|+\sigma_s(\tau')^2+\sigma_s(\tau)^2\\
&\qquad\leq \frac12D^2\sigma_s(\delta)^2+4\sigma_s(\tau')^2+\sigma_s(\tau)^2\\
&\qquad\leq \frac12D^2\sigma_s(\delta)^2+\frac{5}{16h^2}D^2.
\end{align*}
Summing over $s\in[h]$ and using the preceding trace identity, we get
\[D^2\tr(\delta^2)\leq\frac12D^2\tr(\delta^2)+\frac{5}{16h}D^2,\]
and so
\[\tr(\delta^2)\leq\frac{5}{8h}<1.\]
This is a contradiction, as $\delta\neq0$ implies that $\tr(\delta^2)$ is a positive integer by Facts 1 and 2.
Hence $(\cP,\cL)$ must be an induced matching.

It remains to choose $X$ and $Y$. Every $x\in\pi(W)$ lies in $\Lambda(R/(4h^2P))$, so
$$\tr(x^2) = \sum_{s = 1}^h \sigma_s(x)^2 \leq h\cdot \frac{R^2}{16h^2}< R^2.$$
Furthermore, we know that $\tr(x^2)$ is a nonnegative integer. Therefore $\tr(x^2)$
takes at most $R^2+1$ values. By pigeonholing, we can choose $X \subseteq\pi(W)$ satisfying property (2) with size
$$\abs{X} \geq \frac{\prod_{i=1}^k \abs{\Lambda(R_i/(4dh^2P))}}{R^2+1}.$$
Similarly, for each $y \in \Lambda(R)$, we have
$$\tr(y) = \sum_{i = 1}^h \sigma_i(y) \in [-h^2PR,h^2PR].$$
Therefore, $\tr(y)$ takes at most $2h^2PR + 1$ values, thus we can choose $Y \subseteq\Lambda(R)$ satisfying property (3) with size
$$\abs{Y} \geq \frac{\abs{\Lambda(R)}}{2h^2PR+1}.$$
We thus have
$$\IM^{\times}(d, q) \geq \frac{1}{(R^2+1) \cdot (2h^2PR + 1)^{d - 1}} \cdot \abs{\Lambda(R)}^{d - 1} \cdot \prod_{i=1}^k \abs{\Lambda(R_i/(4dh^2P))}.$$
Since $|\Lambda(T)|=(2\floor{T}+1)^h$, for large $q$ relative to $\cO$ and $d$, this gives
$$\IM^{\times}(d,q)\gtrsim_{\cO,d} R^{-2-(d-1)}R^{h(d-1)}\prod_{i=1}^k R_i^h.$$
Recalling $R_i=\floor{R^{2^{i-d}}}$, $R=q^{1/h}/(10h^2P^2)$, and
$\sum_{i=1}^{d-1}2^{i-d}=1-2^{1-d}$, we obtain
$$\IM^{\times}(d,q)\gtrsim_{\cO,d}q^{d-2^{1-d}-(d+1)/h},$$
as desired.
\end{proof}
We use the same quadratic-residue argument to complete the proof of the main result.

\begin{proof}[Proof of \cref{thm:nikodym-lower}]
    The case $d=1$ follows from a one-point matching, so assume $d\geq2$.
    It suffices to show that, for every $\varepsilon > 0$, there exists some $Q > 0$ such that for every prime $q > Q$ we have
    $$\IM^{\times}(d, q) \geq q^{d - 2^{1 - d} - \varepsilon}.$$
    First choose $m$ so large that
    $2^{-m}<\varepsilon/(2(d+1))$, and let $\cA_m$ be the family in Proposition~\ref{prop:number-field-exists}. Let $c_{m,d}$ be the minimum of the constants $c_{\cO,d}$ in Lemma~\ref{lem:number-field-construction-anyd} over the rings $\cO=\ZZ[\sqrt{p_1},\ldots,\sqrt{p_m}]$ associated with tuples in $\cA_m$. Since $c_{m, d}$ is fixed and positive, for
    all sufficiently large $q$ we have $c_{m, d}\geq q^{-\varepsilon/2}$ and some tuple in $\cA_m$ consists entirely of nonzero quadratic residues modulo $q$. Applying Lemma~\ref{lem:number-field-construction-anyd} to the corresponding ring $\cO$, we have
    $$\IM^{\times}(d, q) \geq c_{m, d} \cdot q^{d - 2^{1 - d} - (d+1) \cdot 2^{-m}} \geq q^{-\varepsilon/2} \cdot q^{d - 2^{1 - d} - \varepsilon / 2} \geq q^{d - 2^{1 - d} - \varepsilon}$$
    as desired.
\end{proof}

\subsection{Connecting the lower and upper bound proofs}
We end with a brief remark on how the proof of the induced matching upper bound in Section~\ref{sec:upper-1} connects with construction we just presented. The polynomial method argument, Lemma~\ref{lem:key-parameter-counting}, predicts that we can find transversal polynomials $f_1, \cdots, f_{d - 1}$ on $\bar{F}^d$ that vanish on $\cL$'s algebraic completion, with degrees
$$\deg f_1 = q^{1 + 2^{1 - d} + o(1)}, \deg f_2 = q^{1 + 2^{2 - d} + o(1)}, \cdots, \deg f_{d - 1} = q^{1 + 2^{-1} + o(1)}.$$
How do we locate such polynomials for the construction in \cref{lem:number-field-construction-anyd}? 

It turns out these degree requirements correspond precisely to our choice of the digit decomposition. Specifically, note that the slope in the $y_1$--coordinate is $\bar{z}_1$ for some  $z_1 \in \Lambda(R_1/(4dh^2P))$. Thus, we can take $f_1$ to be
$$f_1(\bar{x}, \bar{y}_1, \cdots, \bar{y}_{d - 1}) = \prod_{z_1 \in \Lambda(R_1/(4dh^2P))} \left((\bar{y}_1 - \bar{z}_1 \cdot \bar{x})^q - (\bar{y}_1 - \bar{z}_1 \cdot \bar{x})\right).$$
Then $f_1$ vanish on $\cL$'s completions, and its degree is
$$\deg f_1 = q \cdot \abs{\Lambda(R_1/(4dh^2P))} \asymp_{\cO,d}  q \cdot R_1^{h} \asymp_{\cO,d}  q^{1 + 2^{1 - d}}.$$
Similarly, we can take
$$f_i(\bar{x}, \bar{y}_1, \cdots, \bar{y}_{d - 1}) = \prod_{z_i \in \Lambda(R_i/(4dh^2P))} \left((\bar{y}_i - \bar{z}_i \cdot \bar{x})^q - (\bar{y}_i - \bar{z}_i \cdot \bar{x})\right).$$
Then $f_i$ vanish on $\cL$'s completions with degree
$$\deg f_i = q \cdot \abs{\Lambda(R_i/(4dh^2P))} \asymp_{\cO,d} q \cdot R_i^{h} \asymp_{\cO,d}  q^{1 + 2^{i - d}}.$$
Thus, the digit decomposition in the lower bound construction aligns cleanly with the algebraic requirement imposed by the upper bound proof.

\bibliographystyle{amsplain0}
\bibliography{ref_joints}

@article{Cha89,
	author = {Chardin, Marc},
	fjournal = {Bulletin de la Soci\'et\'e{} Math\'ematique de France},
	issn = {0037-9484,2102-622X},
	journal = {Bull. Soc. Math. France},
	mrclass = {13F20 (14M10)},
	mrnumber = {1020108},
	mrreviewer = {Liam\ O'Carroll},
	number = {3},
	pages = {305--318},
	title = {Une majoration de la fonction de {H}ilbert et ses cons\'equences pour l'interpolation alg\'ebrique},
	url = {http://www.numdam.org/item?id=BSMF_1989__117_3_305_0},
	volume = {117},
	year = {1989}}

@article {Sta78,
    AUTHOR = {Stanley, Richard P.},
     TITLE = {Hilbert functions of graded algebras},
   JOURNAL = {Advances in Math.},
  FJOURNAL = {Advances in Mathematics},
    VOLUME = {28},
      YEAR = {1978},
    NUMBER = {1},
     PAGES = {57--83},
      ISSN = {0001-8708},
   MRCLASS = {13D10 (13H10)},
  MRNUMBER = {485835},
MRREVIEWER = {Idun\ Reiten},
       DOI = {10.1016/0001-8708(78)90045-2},
       URL = {https://doi.org/10.1016/0001-8708(78)90045-2},
}

@article{Som97,
	author = {Sombra, Mart\'in},
	doi = {10.1016/S0022-4049(97)00028-5},
	fjournal = {Journal of Pure and Applied Algebra},
	issn = {0022-4049,1873-1376},
	journal = {J. Pure Appl. Algebra},
	mrclass = {13D40 (13P10)},
	mrnumber = {1457856},
	mrreviewer = {Marc\ Chardin},
	note = {Algorithms for algebra (Eindhoven, 1996)},
	pages = {565--599},
	title = {Bounds for the {H}ilbert function of polynomial ideals and for the degrees in the {N}ullstellensatz},
	url = {https://doi.org/10.1016/S0022-4049(97)00028-5},
	volume = {117/118},
	year = {1997}}

@article{SS08,
	Author = {Saraf, Shubhangi and Sudan, Madhu},
	Doi = {10.2140/apde.2008.1.375},
	Fjournal = {Analysis \& PDE},
	Issn = {2157-5045},
	Journal = {Anal. PDE},
	Mrclass = {52C17 (05B25)},
	Mrnumber = {2490295},
	Number = {3},
	Pages = {375--379},
	Title = {An improved lower bound on the size of {K}akeya sets over finite fields},
	Url = {https://mathscinet.ams.org/mathscinet-getitem?mr=2490295},
	Volume = {1},
	Year = {2008}}

@article{DKSS13,
	Author = {Dvir, Zeev and Kopparty, Swastik and Saraf, Shubhangi and Sudan, Madhu},
	Doi = {10.1137/100783704},
	Fjournal = {SIAM Journal on Computing},
	Issn = {0097-5397},
	Journal = {SIAM J. Comput.},
	Mrclass = {68Q87 (51E99)},
	Mrnumber = {3143848},
	Mrreviewer = {Tom Sanders},
	Number = {6},
	Pages = {2305--2328},
	Title = {Extensions to the method of multiplicities, with applications to {K}akeya sets and mergers},
	Url = {https://mathscinet.ams.org/mathscinet-getitem?mr=3143848},
	Volume = {42},
	Year = {2013}}

@incollection{Wol99,
	Author = {Wolff, Thomas},
	Booktitle = {Prospects in mathematics ({P}rinceton, {NJ}, 1996)},
	Mrclass = {42B99 (28A75 42-02 42B25)},
	Mrnumber = {1660476},
	Mrreviewer = {Anthony Carbery},
	Pages = {129--162},
	Publisher = {Amer. Math. Soc., Providence, RI},
	Title = {Recent work connected with the {K}akeya problem},
	Url = {https://mathscinet.ams.org/mathscinet-getitem?mr=1660476},
	Year = {1999}}

@article{Dvir09,
	Author = {Dvir, Zeev},
	Doi = {10.1090/S0894-0347-08-00607-3},
	Fjournal = {Journal of the American Mathematical Society},
	Issn = {0894-0347},
	Journal = {J. Amer. Math. Soc.},
	Mrclass = {52C17 (05B25 42B25)},
	Mrnumber = {2525780},
	Mrreviewer = {Anthony Carbery},
	Number = {4},
	Pages = {1093--1097},
	Title = {On the size of {K}akeya sets in finite fields},
	Url = {https://mathscinet.ams.org/mathscinet-getitem?mr=2525780},
	Volume = {22},
	Year = {2009}}

@article {BC21,
    AUTHOR = {Boris Bukh and Ting-Wei Chao},
     TITLE = {Sharp Density Bounds on the Finite Field {K}akeya Problem},
   JOURNAL = {Discrete Anal.},
  FJOURNAL = {Discrete Analysis},
      YEAR = {2021},
     PAGES = {Paper No. 26, 9pp},
}

@misc {CY26,
    AUTHOR = {Ting-Wei Chao and Hung-Hsun Hans Yu},
     TITLE = {Finite field {N}ikodym problem for spread line sets},
     Note = {\arXiv{2601.20851}}
}

@inproceedings{GKS12,
  author        = {Guo, Alan and Kopparty, Swastik and Sudan, Madhu},
  title         = {New affine-invariant codes from lifting},
  booktitle     = {Proceedings of the 4th Innovations in Theoretical Computer Science Conference},
  series        = {ITCS '13},
  publisher     = {Association for Computing Machinery},
  year          = {2013},
  doi           = {10.1145/2422436.2422494},
  eprint        = {1208.5413},
  archivePrefix = {arXiv},
  url           = {https://doi.org/10.1145/2422436.2422494}
}

@article{Nikodym1927,
  author  = {Nikodym, Otton},
  title   = {Sur la mesure des ensembles plans dont tous les points
             sont rectilin{\'e}airement accessibles},
  journal = {Fundamenta Mathematicae},
  volume  = {10},
  number  = {1},
  pages   = {116--168},
  year    = {1927},
  doi     = {10.4064/fm-10-1-116-168}
}

@article{Falconer1986,
  author  = {Falconer, K. J.},
  title   = {Sets with prescribed projections and {Nikodym} sets},
  journal = {Proceedings of the London Mathematical Society},
  series  = {3},
  volume  = {53},
  number  = {1},
  pages   = {48--64},
  year    = {1986},
  doi     = {10.1112/plms/s3-53.1.48}
}

@incollection{Guth2013,
  author    = {Guth, Larry},
  title     = {Unexpected applications of polynomials in combinatorics},
  booktitle = {The Mathematics of {Paul Erd{\H{o}}s} I},
  editor    = {Graham, Ronald L. and
               Ne{\v{s}}et{\v{r}}il, Jaroslav and
               Butler, Steve},
  edition   = {2},
  publisher = {Springer},
  address   = {New York},
  pages     = {493--522},
  year      = {2013},
  doi       = {10.1007/978-1-4614-7258-2_31}
}

@article{FLS10,
  author  = {Feng, Chunrong and Li, Liangpan and Shen, Jian},
  title   = {Some inequalities in functional analysis, combinatorics,
             and probability theory},
  journal = {The Electronic Journal of Combinatorics},
  volume  = {17},
  number  = {1},
  year    = {2010},
  note    = {Research Paper 58, 12 pp.},
  doi     = {10.37236/330}
}

@article{Tao26,
  author  = {Tao, Terence},
  title   = {New {Nikodym} set constructions over finite fields},
  journal = {Pacific Journal of Mathematics},
  volume  = {345},
  pages   = {169--186},
  year    = {2026},
  doi     = {10.2140/pjm.2026.345.169},
  eprint  = {2511.07721},
  archivePrefix = {arXiv}
}

@article{CPZ25,
  author  = {Cohen, Alex and Pohoata, Cosmin and Zakharov, Dmitrii},
  title   = {Lower bounds for incidences},
  journal = {Inventiones Mathematicae},
  volume  = {240},
  number  = {3},
  pages   = {1045--1118},
  year    = {2025},
  doi     = {10.1007/s00222-025-01331-2}
}

@article{Vinh2011,
  author  = {Vinh, Le Anh},
  title   = {The {Szemer{\'e}di--Trotter} type theorem and the
             sum-product estimate in finite fields},
  journal = {European Journal of Combinatorics},
  volume  = {32},
  number  = {8},
  pages   = {1177--1181},
  year    = {2011},
  doi     = {10.1016/j.ejc.2011.06.008}
}

@misc{HPVZ,
  author        = {Hunter, Zach and Pohoata, Cosmin and
                   Verstraete, Jacques and Zhang, Shengtong},
  title         = {Large point-line matchings and small {Nikodym} sets},
  year          = {2026},
  eprint        = {2601.19879},
  archivePrefix = {arXiv},
  primaryClass  = {math.CO},
  url           = {https://arxiv.org/abs/2601.19879}
}

@misc{Pohoata,
  author        = {Pohoata, Cosmin},
  title         = {The sharp exponent for the minimal distance problem},
  year          = {2026},
  eprint        = {2607.20422},
  archivePrefix = {arXiv},
  url           = {https://arxiv.org/abs/2607.20422}
}

@article{Szonyi1992,
  author  = {Sz{\H{o}}nyi, Tam{\'a}s},
  title   = {Note on the existence of large minimal blocking sets
             in {Galois} planes},
  journal = {Combinatorica},
  volume  = {12},
  number  = {2},
  pages   = {227--235},
  year    = {1992},
  doi     = {10.1007/BF01204725}
}

@incollection{GR90,
  author    = {Graham, S. W. and Ringrose, C. J.},
  title     = {Lower bounds for least quadratic non-residues},
  booktitle = {Analytic Number Theory},
  editor    = {Berndt, Bruce C. and Diamond, Harold G.
               and Halberstam, Heini and Hildebrand, Adolf},
  series    = {Progress in Mathematics},
  volume    = {85},
  pages     = {269--309},
  publisher = {Birkh{\"a}user},
  address   = {Boston, MA},
  year      = {1990},
  doi       = {10.1007/978-1-4612-3464-7_18}
}

@book{Montgomery71,
  author    = {Montgomery, Hugh L.},
  title     = {Topics in Multiplicative Number Theory},
  series    = {Lecture Notes in Mathematics},
  volume    = {227},
  publisher = {Springer-Verlag},
  address   = {Berlin},
  year      = {1971},
  doi       = {10.1007/BFb0060851}
}

@article{Ruzsa1984,
  author  = {Ruzsa, I. Z.},
  title   = {Difference sets without squares},
  journal = {Periodica Mathematica Hungarica},
  volume  = {15},
  number  = {3},
  pages   = {205--209},
  year    = {1984},
  doi     = {10.1007/BF02454169}
}

@misc{BG08,
  author        = {Beigel, Richard and Gasarch, William},
  title         = {Square-difference-free sets of size
                   {$\Omega(n^{0.7334\ldots})$}},
  year          = {2008},
  eprint        = {0804.4892},
  archivePrefix = {arXiv},
  primaryClass  = {math.CO},
  url           = {https://arxiv.org/abs/0804.4892}
}

@article{Lewko2015,
  author  = {Lewko, Mark},
  title   = {An improved lower bound related to the
             {Furstenberg--S{\'a}rk{\"o}zy} theorem},
  journal = {The Electronic Journal of Combinatorics},
  volume  = {22},
  number  = {1},
  pages   = {P1.32},
  note    = {6 pp.},
  year    = {2015},
  doi     = {10.37236/4656}
}

@misc{Krachun2026,
  author        = {Krachun, Dmitry},
  title         = {Square-difference-free sets beyond the
                   three-quarter barrier},
  year          = {2026},
  eprint        = {2608.01325},
  archivePrefix = {arXiv},
  primaryClass  = {math.CO},
  url           = {https://arxiv.org/abs/2608.01325}
}

@misc{OAI26,
  author = {{OpenAI}},
  title = {{A power saving for square-difference-free sets}},
  howpublished = {OpenAI Math Release preprint
                  \href{https://github.com/openai/math/blob/main/preprints/A-power-saving-for-square-difference-free-sets-September-24-2026/paper.pdf}{OAI:A-power-saving-for-square-difference-free-sets-September-24-2026}},
  year = {2026}
}

@misc{palomar,
  author = {{Ting-Wei Chao} and {Zach Hunter} and {Cosmin Pohoata} and {Hung-Hsun Hans Yu} and {Shengtong Zhang}},
  title = {{The sharp finite-field Nikodym exponent}},
  year = {2026},
  howpublished = {Palomar, PALOMAR-2026-09-06-000002 v1},
  url = {https://palomar-registry.org/entry?id=PALOMAR-2026-09-06-000002&version=1},
}

\end{document}